\documentclass[12pt, a4paper]{amsart}
\usepackage{amssymb}
\usepackage{amsmath,esint,enumitem}
\usepackage{colortbl}
\usepackage[dvipsnames]{xcolor}
\usepackage[colorlinks, allcolors=Fuchsia,pdfstartview=,pdfpagemode=UseNone]{hyperref} 
\usepackage{graphics,fullpage}
\usepackage{multirow}
\makeatletter
\@namedef{subjclassname@2020}{\textup{2020} Mathematics Subject Classification}
\makeatother

\newtheorem{theorem}[equation]{Theorem}
\newtheorem{lemma}[equation]{Lemma}

\theoremstyle{definition}
\newtheorem{definition}[equation]{Definition}
\newtheorem{assumption}[equation]{Assumption}

\theoremstyle{remark}
\newtheorem{remark}[equation]{Remark}
\numberwithin{equation}{section}

\let\oldmarginpar\marginpar
\renewcommand\marginpar[1]{\-\oldmarginpar[\raggedleft\footnotesize #1]%
{\raggedright\footnotesize #1}}

\newcommand{ \R }{ \mathbb{R} }
\newcommand{ \Rn }{ {\mathbb{R}^n} }

\renewcommand{\epsilon}{\varepsilon}
\renewcommand{\le}{\leqslant}
\renewcommand{\ge}{\geqslant}
\renewcommand{\leq}{\leqslant}
\renewcommand{\geq}{\geqslant}

\newcommand{\loc}{\mathrm{loc}}

\begin{document}

\title{Calder\'{o}n--Zygmund estimates for orthotropic $p(x)$-Laplace equations with BMO coefficients}

\author{Mikyoung Lee}
\address{Department of Mathematics and Institute of Mathematical Science, Pusan National University, Busan 46241, Republic of Korea}
\email{mikyounglee@pusan.ac.kr}


\date{}
\subjclass[2020]{35J92, 35B65, 35R05}
\keywords{
Calder\'{o}n--Zygmund estimate, 
nonstandard growth, 
orthotropic elliptic equation,
variable exponent}

\begin{abstract}
We establish local Calder\'{o}n--Zygmund type estimates for weak solutions to nonhomogeneous orthotropic elliptic equations with variable exponent growth and discontinuous coefficients.
The principal part of the operator exhibits a componentwise structure where the ellipticity along each coordinate direction is governed by the respective directional component of the gradient rather than by its Euclidean norm.
 Under a suitable $(\delta,R)$-vanishing condition that  controls the local oscillation of the variable exponent $p(\cdot)$ and allows coefficients with small bounded mean oscillation (BMO) seminorms, we prove that the local integrability properties of the nonhomogeneous datum are inherited by the variable exponent energy density of the gradient.
\end{abstract}

\maketitle


\section{Introduction}\label{sect:intro}
Nonlinear elliptic equations with nonstandard growth have been extensively studied over the past few decades, motivated both by their intrinsic analytical interest and by their applications to physical models such as electrorheological fluids \cite{Ru00}, elastic mechanics \cite{Zhikov86}, and image restoration \cite{ChLeRa06}, where the constitutive properties depend on the spatial position. A prototypical class is provided by variational integrals and elliptic equations with variable exponent growth, where the constant exponent $p$ in the standard $p$-growth condition is replaced by a measurable   function $p(\cdot)$. The corresponding model operator is the $p(x)$-Laplacian 
\[
\Delta_{p(x)}u := \operatorname{div}\bigl(|\nabla u|^{p(x)-2}\nabla u\bigr).
\]
Such problems constitute a representative class of nonlinear elliptic equations with nonstandard growth and nonuniform ellipticity; see, for instance, \cite{AceMin01,DieRuz03,DieHHR11,HarHasLeNuo10,Mar91,Zhikov95} and the references therein.

A fundamental problem in the regularity theory of nonlinear elliptic equations is to derive Calder\'{o}n--Zygmund type estimates, which establish quantitative local bounds for the gradient of a weak solution in terms of the prescribed datum. In the classical setting of standard $p$-growth, represented by the nonhomogeneous model 
\[
\operatorname{div}(|\nabla u|^{p-2}\nabla u) = \operatorname{div}(|F|^{p-2}F)  \quad\text{in }\Omega,
\]
this principle yields the following fundamental implication:
\[
|F|^p \in L^q_{\mathrm{loc}}(\Omega) \quad\Longrightarrow\quad |\nabla u|^p \in L^q_{\mathrm{loc}}(\Omega),  \quad \text{for any } q > 1.
\]
The Calder\'{o}n--Zygmund theory for nonlinear elliptic equations was initiated by Iwaniec~\cite{Iwa83} for the $p$-Laplace equation and subsequently extended to $p$-Laplace systems by DiBenedetto and Manfredi~\cite{DiBeMan93}. 
In particular, in the context of nonstandard growth, a foundational local Calder\'{o}n--Zygmund type estimate was established by Acerbi and Mingione~\cite{AceMin05} for a class of nonlinear elliptic problems under variable exponent  growth conditions with continuous coefficients.
Subsequent developments in the variable exponent setting have extended this line of research to encompass elliptic operators with discontinuous coefficients satisfying suitable vanishing mean oscillation (VMO) or small BMO conditions, as well as problems posed on nonsmooth domains; see, e.g., \cite{BO16, BOP17, BOR16,BOY18, Ok16}.
We also refer to \cite{Min06} for a comprehensive overview of the regularity theory for nonlinear elliptic equations, including problems with nonstandard growth. 

The purpose of the present paper is to extend Calder\'{o}n--Zygmund type estimates to the setting of orthotropic elliptic equations with variable exponent growth. More precisely, we investigate weak solutions to the nonhomogeneous problem
\begin{equation}\label{maineq}
\sum_{i=1}^n \bigl( a_i(x)|u_{x_i}|^{p(x)-2}u_{x_i} \bigr)_{x_i} = \sum_{i=1}^n \bigl( |f_i|^{p(x)-2}f_i \bigr)_{x_i} \quad\text{in }\Omega,
\end{equation}
where $\Omega\subset\mathbb{R}^n$ ($n\geq2$) is a bounded domain and $F=(f_1,\ldots,f_n)$. The coefficient functions $a_i (\cdot)$ are assumed to be measurable and uniformly bounded above and away from zero in $\Omega$, but need not be continuous. The precise regularity assumptions on both the variable exponent $p(\cdot)$ and the coefficients $a_i(\cdot)$ are formulated via a vanishing condition introduced in Section~\ref{sec:mainresult}, which combines the log-H\"{o}lder continuity of $p(\cdot)$ and the small BMO conditions on $a_i(\cdot)$ at a given scale.
We prove the following implication:
\[
|F|^{p(\cdot)} \in L_{\loc}^{q}(\Omega) \quad\Longrightarrow\quad |\nabla u|^{p(\cdot)} \in L_{\loc}^{q}(\Omega) \quad \text{for any } q > 1,
\]
together with the quantitative gradient estimate
\[
\fint_{B_r} |\nabla u|^{p(x)q}\,dx \le c\bigg( \fint_{B_{2r}} | \nabla u|^{p(x)}\,dx \bigg)^q + c\fint_{B_{2r}} |F|^{p(x)q}+1 \,dx
\]
for any small ball $B_{2r}\Subset\Omega$, where the constant $c\ge1$ depends only on the structural data and $q$.

The principal part of \eqref{maineq} has an orthotropic structure, since its dependence on the gradient separates along the coordinate directions. This feature leads to an ellipticity behavior that differs substantially from that of the $p(x)$-Laplacian. To illustrate this point, let us formally freeze the spatial variable $x$ and consider the model case $a_i\equiv1$. 
The $p(x)$-Laplacian is associated with the energy density $\Phi(x,\xi) = \frac{1}{p(x)}|\xi|^{p(x)}$, whose Hessian with respect to $\xi$ satisfies
\[
\min\{1,p(x)-1\} |\xi|^{p(x)-2}|\eta|^2 \leq \left\langle D_\xi^2\Phi(x,\xi)\eta,\eta \right\rangle \leq \max\{1,p(x)-1\} |\xi|^{p(x)-2}|\eta|^2
\]
for every $\xi \neq 0$ and $\eta\in\mathbb{R}^n$. 
Hence, the ellipticity is controlled by a single scalar weight depending only on $|\xi|$. By contrast, the orthotropic operator is associated with the separable energy density $\Psi(x,\xi) = \frac{1}{p(x)} \sum_{i=1}^n|\xi_i|^{p(x)}$. Away from the coordinate hyperplanes, its Hessian is strictly diagonal:
\[
D_\xi^2\Psi(x,\xi) = \bigl(p(x)-1\bigr) \operatorname{diag} \left( |\xi_1|^{p(x)-2}, \ldots, |\xi_n|^{p(x)-2} \right),
\]
implying that
\[
\left\langle D_\xi^2\Psi(x,\xi)\eta,\eta \right\rangle = \bigl(p(x)-1\bigr) \sum_{i=1}^n |\xi_i|^{p(x)-2}\eta_i^2.
\]
Thus, the ellipticity in the $i$-th coordinate direction is governed by the individual component $|\xi_i|$, rather than by $|\xi|$. When $p(x)>2$, the operator is componentwise degenerate: the ellipticity in the direction $e_i$ vanishes whenever $\xi_i=0$, even if $|\xi|$ is arbitrarily large. When $1<p(x)<2$, the corresponding directional coefficient becomes singular as $\xi_i\to0$, while in the limiting case $p(x)=2$, the operator reduces to a uniformly elliptic diagonal operator.

The regularity theory for orthotropic equations has attracted considerable attention in recent years. An important step was taken by Bousquet, Brasco, and Julin~\cite{BouBraJul16}, who established local Lipschitz regularity for every $p\geq 2$ in the planar case and for $p\geq 4$ in arbitrary dimensions. These dimensional and exponent restrictions were subsequently removed in~\cite{BouBraLeoVer18}, where local Lipschitz regularity was proved in every dimension for the full range $p\geq 2$. For homogeneous equations with a single constant exponent, local $C^1$-regularity was also established in the planar case~\cite{BouBra18}. More recently, gradient bounds and higher differentiability results have been extended to orthotropic functionals with genuinely nonstandard, direction-dependent growth, covering both the superquadratic~\cite{BouBra20} and subquadratic~\cite{BouBraLeo24} regimes. These results show that strong gradient regularity may persist despite the componentwise degeneracy or singularity of the operator and the consequent failure of isotropic ellipticity. We refer to \cite{ALM2026,CupMarMas09,Dem16,Lieberman05} for further regularity results on orthotropic problems.

Despite these advances, the gradient regularity theory for orthotropic equations has been developed largely in autonomous or spatially homogeneous settings. To the best of our knowledge,  Calder\'{o}n--Zygmund estimates have not previously been established for orthotropic equations combining variable exponent growth with discontinuous leading coefficients.
This problem is not covered by the corresponding theory for the isotropic $p(x)$-Laplacian: even after freezing the exponent and the coefficients, the resulting comparison operator remains componentwise degenerate or singular, and its ellipticity cannot be described by a single scalar weight depending on $|\nabla u|$.
In the present paper, we overcome this difficulty by imposing suitable vanishing conditions on $p(\cdot)$ and, separately, on each coefficient $a_i(\cdot).$ Under these conditions, we establish Calder\'{o}n--Zygmund estimates in a spatially nonhomogeneous orthotropic setting in which ellipticity is determined componentwise and the leading coefficients are allowed to be discontinuous.

Our proof relies on a perturbative comparison scheme, wherein the local Lipschitz regularity theory for homogeneous, constant-exponent orthotropic equations developed by Bousquet, Brasco, Leone, and Verde \cite{BouBraLeoVer18} plays an essential role. On a sufficiently small ball, the original solution is compared with the solution of an orthotropic homogeneous equation obtained by freezing the exponent to a constant and replacing the coefficients with suitable local averages. The small mean oscillation of the coefficients and the small oscillation of $p(\cdot)$ provide quantitative control over the resulting comparison errors. 
At this stage, to deduce the crucial local gradient $L^\infty$ bounds for this frozen problem, we appropriately adapt the regularity results of \cite{BouBraLeoVer18} via an anisotropic coordinate transformation. Because this scaling normalizes the operator but deforms Euclidean balls into ellipsoids, we employ a precise covering argument to recover the Lipschitz estimates on standard balls while explicitly tracking the anisotropy ratio. This step ultimately enables us to obtain a precise approximation by a function with a well-controlled gradient. 
In the final stage, we employ the so-called maximal function-free approach, introduced in \cite{AceMin07}. Using a stopping time argument and Vitali's covering lemma, we first estimate the integrals of $|\nabla u|^{p(x)}$ over its upper-level sets. Then applying Fubini's theorem and a truncation argument, we conclude our main results.

The paper is organized as follows. In Section~\ref{sec:mainresult}, we introduce the variable exponent spaces, formulate the structural and vanishing assumptions, and state the main result. Section~\ref{sec:comparison} is devoted to the analysis of the comparison problems and the derivation of the estimates required for the perturbation argument. Finally, Section~\ref{sect:proofCZ} establishes the level-set decay estimates and completes the proof of Theorem~\ref{mainthm}.

\section{Preliminaries  and Main Result}\label{sec:mainresult}
Let $\Omega$ be a bounded domain in $\Rn$ with $n \ge 2$. 
For $x_0\in \Rn$ and $r>0$, we write $B_r(x_0)$ for the open ball centered at $x_0$ with radius $r$. When the center is clear from the context, we simply write $B_r$ in place of $B_r(x_0)$. 
Given a set $E\subset \Rn$, its usual characteristic function  $\chi_E$ is defined by 
$\chi_E(x)=1$ if $x\in E$ and $\chi_E(x)=0$ if $x\not\in E$. 
For a  measurable function $g : E \to \R$ with  a measurable set $E\subset\Rn$ with $0<|E|<\infty$, we denote the average of $g$ over $E$ by 
\[
\overline{g}_E := 
\fint_E g\, dx := \frac{1}{|E|}\int_E g \,dx.
\] 
The symbol $c>0$ without subscript denotes a generic constant, possibly changing from line to line, depending on the structural data.

Let us consider a variable exponent function $p(\cdot):\R^n \to (1,\infty)$ 
satisfying
\begin{equation}\label{px_bdd}
1<\gamma_1 \le p(x) \le \gamma_2 < \infty
\quad\text{for all }x\in\R^n,
\end{equation}
for some constants $\gamma_1$ and $\gamma_2$.
The variable exponent Lebesgue space $L^{p(\cdot)}(\Omega)$ is defined by the set of all measurable functions $g: \Omega \rightarrow \R$ such that the modular
\[
\varrho_{p(\cdot)}(g):=\int_{\Omega} |g(x)|^{p(x)} dx<\infty.
\]
 From the assumption \eqref{px_bdd}, this space $L^{p(\cdot)}(\Omega)$ is a reflexive Banach space equipped with the following Luxemburg norm
\[
\Vert g \Vert_{L^{p(\cdot)}(\Omega)} =  \inf \left\{ \lambda>0 : \int_{\Omega} \left(\frac{|g(x)|}{\lambda}\right)^{p(x)}\,dx \leq 1 \right\}.
\]
The variable exponent Sobolev space $W^{1,p(\cdot)}(\Omega)$ consists of functions $g \in L^{p(\cdot)}(\Omega)$ such that $|\nabla g| \in L^{p(\cdot)}(\Omega)$, equipped with the norm
\[
 \| g \|_{W^{1,p(\cdot)}(\Omega)} = \| g\|_{L^{p(\cdot)}(\Omega)} + \|\nabla g\|_{L^{p(\cdot)}(\Omega)}.
\]
 As in the case of classical Sobolev spaces, $W_0^{1,p(\cdot)}(\Omega)$ is defined as the closure of  $C^{\infty}_{0}(\Omega)$ in $W^{1,p(\cdot)}(\Omega)$.
For further discussion about
the variable exponent Lebesgue and Sobolev spaces, we refer to \cite{DieHHR11} and the references therein.

In this paper, we assume that the coefficient functions $a_i(\cdot):\R^n\to\R$
are measurable and satisfy 
 \[
\nu\leq a_i(x)\leq L
\quad\text{for a.e. }x\in\Omega,\quad i=1,\ldots,n,
\]
for some constants $0<\nu\leq1\leq L$. For simplicity, we write $a(\cdot):=(a_1(\cdot),\ldots,a_n(\cdot))$.
The precise regularity assumptions on the coefficients $a_i(\cdot)$ and the
exponent $p(\cdot)$ are formulated in terms of a vanishing condition, which
combines log-H\"older continuity of $p(\cdot)$ and small BMO seminorms of
$a_i(\cdot)$ at a given scale as follows:
\begin{assumption}
\label{ass:vanishing}
For any $R \in (0,1]$ and  $\delta\in(0,1)$, we say that $(p(\cdot),a(\cdot))$
is $(\delta,R)$-vanishing if the following conditions are satisfied:
\begin{itemize}
\item[(1)] $p(\cdot)$ is continuous and satisfies
\[
|p(x)-p(y)|\le \omega(|x-y|)\quad\text{for all }x,y\in\R^n,
\]
where 
 $\omega:[0,\infty)\to[0,\infty)$ is a non-decreasing modulus of continuity
such that
\[
\sup_{0<r\le R}\omega(r)\log\Big(\frac1r\Big)\le\delta.
\]

\item[(2)] For each $i=1,\dots,n$, the coefficient $a_i(\cdot)$ has
small BMO seminorm at scale $R$, i.e.,
\[
[a_i]_{\mathrm{BMO}(R)}
:=\sup_{0<\rho\le R}\sup_{y\in\R^n}
\fint_{B_\rho(y)}|a_i(x)-\overline{a_i}_{B_\rho(y)}|\,dx
\le\delta.
\]
\end{itemize}
\end{assumption}
Under the assumption (1) on $p(\cdot)$ with $\delta< 1$ in Assumption~\ref{ass:vanishing}, we remark that 
$ r^{-\omega(r)} \le e$ for every $0 < r \le R$. 
As usual we shall deal with weak solutions as follows:

\begin{definition}\label{def:weaksol}
We say that $u \in W^{1,p(\cdot)}(\Omega)$ is a weak solution of \eqref{maineq} if 
\begin{equation}\label{weakform}
\sum_{i=1}^n\int_{\Omega}  a_i(x)|u_{x_i}|^{p(x)-2}u_{x_i} \varphi_{x_i} \,dx = \sum_{i=1}^n\int_{\Omega} |f_i|^{p(x)-2} f_i \varphi_{x_i} \,dx
\end{equation}
holds for any test function $\varphi \in W^{1,p(\cdot)}(\Omega) $ with compact support in $\Omega.$ 
\end{definition}

Our main result is as follows:
\begin{theorem}\label{mainthm}
Let $u \in W^{1,p(\cdot)}(\Omega)$  be a weak solution to \eqref{maineq}.
Suppose $|F|^{p(\cdot)} \in L_\loc^{q}(\Omega)$ for some $q > 1$, where  $F = (f_1, f_2, \dots, f_n)$. Then
there exists a small $\delta\in(0,1)$ depending on $n,\nu, L,\gamma_1, \gamma_2$ and $q$ such that if $(p(\cdot),a(\cdot))$ is $(\delta,R)$-vanishing for some $R\in (0,1]$,  we have $| \nabla u|^{p(\cdot)} \in L_\loc^{q}(\Omega)$
with the estimate
\begin{equation}\label{CZestimate}
\begin{split}
&\fint_{B_r} |\nabla u|^{p(x)q}\,dx 
\le c\bigg( \fint_{B_{2r}} | \nabla u|^{p(x)}\,dx \bigg)^q +  c\fint_{B_{2r}} |F|^{p(x)q}+1\,dx
\end{split}
\end{equation}
for some $c=c(n,\nu, L,\gamma_1, \gamma_2, q)\ge 1$ and for any $B_{2r}\subset\Omega'\Subset\Omega$ with $2r \le r_0$, where $r_0=r_0(n,\nu, L, \gamma_1, \gamma_2, \omega(\cdot), q, R, K_{\Omega'})>0$ is given in \eqref{def2:r0}. 
\end{theorem}

$ | \nabla u|^{p}\in L_\loc^{\phi}(\Omega)$
\begin{equation}
\begin{split}
&\fint_{B_r} \phi( |\nabla u|^{p})\,dx 
\le c \phi \bigg( \fint_{B_{2r}}  \nabla u|^{p(x)}\,dx \bigg) +  c\fint_{B_{2r}} \phi( |F|^{p})\,dx
\end{split}
\end{equation}

\section{Higher integrability and Comparison estimates}\label{sec:comparison}

We recall the Lipschitz regularity for weak solutions to the orthotropic
$\gamma$-Laplace equation. 
In the quadratic and superquadratic regime $\gamma \ge 2$, this result was proved in
\cite{BouBraLeoVer18}. 
In the subquadratic case $1<\gamma<2$, the orthotropic singularity can be
absorbed by the general regularity theory for anisotropic convex
functionals; see, for instance,
\cite{FonFus97,FonFusMar02}.

\begin{lemma}\label{lem:Lip}
Let $1<\gamma<\infty$ and let $w \in W^{1,\gamma}(B_r)$ be a weak solution to 
\[
\sum_{i=1}^n \big(|w_{x_i}|^{\gamma-2} w_{x_i}\big)_{x_i} =0 \ \ \text{ in } B_r.
\]
Then 
we have 
\[
\| \nabla w \|_{L^{\infty}(B_{r/2})} \le c \bigg(\fint_{B_{r}} |\nabla w |^\gamma\,dx\bigg)^{\frac1\gamma}
\]
 for some constant $c = c (n, \gamma)>1$. 
\end{lemma}

Throughout this section, we assume that $(p(\cdot),a(\cdot))$ is $(\delta,R)$-vanishing in the sense of Assumption~\ref{ass:vanishing}, for some $R \in (0,1]$.
The parameter $\delta\in(0,1)$ will be chosen sufficiently small in Section~\ref{sect:proofCZ}.

We need the following higher integrability. 
\begin{lemma}\label{lem:Highint}
 Let $u \in W^{1,p(\cdot)}(\Omega)$ be a weak solution of \eqref{maineq} in $\Omega$.  Suppose $|F|^{p(\cdot)}\in L_\loc^q(\Omega)$ with $q >1$, where $F=(f_1, f_2, \dots, f_n).$ Then 
there exists 
$\sigma_0=\sigma_0(n, \nu, L, \gamma_1, \gamma_2) \in (0,1]$ with $ \sigma_0 <  q-1$ such that for every $\sigma \in (0, \sigma_0]$ and every $B_{2\rho} \subset B_{r_0} \subset \Omega' \Subset \Omega$ with $r_0$ satisfying 
\begin{equation}\label{def:r0_pre}
r_0 \le \min\Big\{ \frac{R}{2}, \frac{1}{2K_0}\Big\}  \text{ and }
\omega(2r_0) \le \sqrt{\frac{n+1}{n}} -1,
\end{equation}
where 
\[
K_0:= \int_{\Omega'} | \nabla u |^{p(x)}\, dx +1 \ge 1,
\] 
we have
\begin{equation}\label{est:highint}
\bigg(\fint_{B_{\rho}} | \nabla u|^{p(x)(1+\sigma)}\,dx \bigg)^{\frac1{1+\sigma}} \le c  \fint_{B_{2\rho}} | \nabla u|^{p(x)}\,dx + c \bigg(\fint_{B_{2\rho}} |F|^{p(x)(1+\sigma)}+1\,dx \bigg)^{\frac1{1+\sigma}} 
\end{equation}
for some constant $c=c(n, \nu, L, \gamma_1, \gamma_2)>0$.
\end{lemma}
\begin{proof}
If $B_{2\rho} \subset B_{r_0}$, we set 
\[
p_1 : = \min_{x\in B_{2\rho}} p(x) \text{ and } \  p _2: = \max_{x\in B_{2\rho}} p(x).
\]
Note that $p_2-p_1 \le \omega(4\rho)$ and from \eqref{def:r0_pre}, 
\begin{equation}\label{def:s}
1\le \frac{p_2}{p_1}
\le \sqrt{\frac{n+1}{n}}=: s.
\end{equation}
Let us consider a cut-off function $\eta \in C_0^\infty(B_{2\rho})$ such that $0\le \eta \le 1$ in $B_{2\rho}$, $\eta \equiv 1$ on $B_{\rho}$ and $|\nabla\eta| \le 2/\rho$.
We use $\varphi := \eta^{p_2}(u-\overline{u}_{B_{2\rho}})$ as a test function in  \eqref{weakform} to discover that
 \[
 \begin{split}
&\nu \sum_{i=1}^n\int_{B_{2\rho}} \eta^{p_2}  |u_{x_i}|^{p(x)} \,dx\\
 & \le \sum_{i=1}^n\int_{B_{2\rho}}  a_i(x) \eta^{p_2}  |u_{x_i}|^{p(x)}  \,dx \\
 & \quad =  - \sum_{i=1}^n\int_{B_{2\rho}}  p_2  a_i(x)|u_{x_i}|^{p(x)-2}u_{x_i}  \eta^{p_2-1} \eta_{x_i}(u-\overline{u}_{B_{2\rho}})\\
 & \qquad +\sum_{i=1}^n\int_{B_{2\rho}} |f_i|^{p(x)-2} f_i \big\{p_2 \eta^{p_2-1} \eta_{x_i}(u-\overline{u}_{B_{2\rho}})+\eta^{p_2}u_{x_i}\big\} \,dx\\
& \le \sum_{i=1}^n\int_{B_{2\rho}}  L p_2\eta^{p_2-1}|u_{x_i}|^{p(x)-1}   \eta_{x_i}|u-\overline{u}_{B_{2\rho}}|\,dx\\
 & \quad +\sum_{i=1}^n\int_{B_{2\rho}}p_2 |f_i|^{p(x)-1}  \eta^{p_2-1} \eta_{x_i} |u-\overline{u}_{B_{2\rho}}|\,dx+\sum_{i=1}^n\int_{B_{2\rho}} |f_i|^{p(x)-1} \eta^{p_2}|u_{x_i}| \,dx.
 \end{split}
 \]
 Here, applying Young's inequality with the fact that
 \[
 \frac{(p_2-1)p(x)}{p(x)-1} \ge p_2 \ \text{ for any } x \in B_{2\rho},
 \]
 we obtain that 
  \[
 \begin{split}
 &\sum_{i=1}^n\int_{B_{2\rho}}  Lp_2\eta^{p_2-1}|u_{x_i}|^{p(x)-1}   \eta_{x_i}|u-\overline{u}_{B_{2\rho}}|\,dx\\
 & \le  \sum_{i=1}^n \int_{B_{2\rho}} \tau \eta^{p_2} |u_{x_i}|^{p(x)}\,dx +c(\tau) \int_{B_{2\rho}} \frac{|u-\overline{u}_{B_{2\rho}}|^{p_2}}{\rho^{p_2}} +1 \,dx
 \end{split}
 \]
 and 
   \[
 \begin{split}
 &\sum_{i=1}^n\int_{B_{2\rho}} |f_i|^{p(x)-1} \eta^{p_2}|u_{x_i}| \,dx  \le \sum_{i=1}^n\int_{B_{2\rho}}\tau  \eta^{p_2}|u_{x_i}|^{p(x)} \,dx+ c(\tau) \sum_{i=1}^n\int_{B_{2\rho}}  |f_i|^{p(x)} \,dx
 \end{split}
 \]
 for any $\tau \in (0,1)$, where $c(\tau)=c(\tau, n, \nu, L, \gamma_1, \gamma_2)>0$.
Similarly, we deduce that
   \[
 \begin{split}
 &  \sum_{i=1}^n\int_{B_{2\rho}}p_2 \eta^{p_2-1}  |f_i|^{p(x)-1} \eta_{x_i} |u-\overline{u}_{B_{2\rho}}|\,dx \le c \sum_{i=1}^n \int_{B_{2\rho}}   |f_i|^{p(x)}\,dx +c\int_{B_{2\rho}} \frac{|u-\overline{u}_{B_{2\rho}}|^{p_2}}{\rho^{p_2}} +1 \,dx
 \end{split}
 \]
for some constant $c=c(n, \nu, L, \gamma_1, \gamma_2)>0$. 
In turn, we combine the previous estimates and choose $\tau=\tau(n, \nu, L, \gamma_1, \gamma_2)$ small enough, in order to obtain the following Caccioppoli type inequality:
\[
 \sum_{i=1}^n\int_{B_{\rho}}  |u_{x_i}|^{p(x)} \,dx \le  c\int_{B_{2\rho}} \frac{|u-\overline{u}_{B_{2\rho}}|^{p_2}}{\rho^{p_2}} +1 \,dx+c \sum_{i=1}^n\int_{B_{2\rho}}  |f_i|^{p(x)} \,dx
 \]
for some constant $c=c(n, \nu, L, \gamma_1, \gamma_2)>0$. 
Then we derive that
   \[
 \begin{split}
  & \fint_{B_{\rho}}  |\nabla u|^{p(x)} \,dx \le n^{\gamma_2-1} \sum_{i=1}^n\fint_{B_{\rho}}  |u_{x_i}|^{p(x)} \,dx \\
  &\quad \le  c\fint_{B_{2\rho}} \frac{|u-\overline{u}_{B_{2\rho}}|^{p_2}}{\rho^{p_2}} +1\,dx+c \sum_{i=1}^n\fint_{B_{2\rho}}  |f_i|^{p(x)} \,dx\\
    &\quad\le  c\bigg(\fint_{B_{2\rho}} |\nabla u |^{\frac{p_1}{s}} \,dx\bigg)^{\frac{sp_2}{p_1}}+c \fint_{B_{2\rho}}  |F|^{p(x)} +1\,dx\\
    &\quad  \le c\bigg(\fint_{B_{2\rho}} |\nabla u |^{p(x)}+1 \,dx\bigg)^{\frac{s(p_2-p_1)}{\gamma_1}}\bigg(\fint_{B_{2\rho}} \big[ |\nabla u |+1\big]^{\frac{p(x)}{s}} \,dx\bigg)^{s}+c \fint_{B_{2\rho}}  |F|^{p(x)}+1 \,dx,
 \end{split}
 \]
by applying the Sobolev--Poincar\'e inequality (see, for instance, \cite[Corollary~1.64]{MaZi97}) with the fact from \eqref{def:s} that $
 \frac{p_1}{s} \ge \frac{p_2}{s^2}=\frac{np_2}{n+1}
 $ and 
 $
\big(\frac{p_1}{s} \big)^* \ge  \big( \frac{np_2}{n+1}\big)^*=p_2.
$
Here, we deduce that
\[
\begin{split}
\bigg(\fint_{B_{2\rho}} |\nabla u |^{p(x)}+1 \,dx\bigg)^{p_2-p_1}  
\le c \bigg(\frac{K_0}{2^n \rho^{n}}\bigg)^{\omega(4\rho)} \le c \bigg(\frac{1}{4\rho}\bigg)^{(n+1)\omega(4\rho)}\le c,
\end{split}
\]
according to Assumption~\ref{ass:vanishing} (1) and \eqref{def:r0_pre}. 
Then we obtain that 
 \[
  \fint_{B_{\rho}}  |\nabla u|^{p(x)} \,dx 
    \le c \bigg(\fint_{B_{2\rho}} \big[ |\nabla u |+1\big]^{\frac{p(x)}{s}} \,dx\bigg)^{s}+c \fint_{B_{2\rho}}  |F|^{p(x)}+1 \,dx, 
 \]
 where $F=(f_1, f_2, \dots,f_n)$.
Hence,
applying Gehring's lemma (see \cite[Theorem~4]{AceMin05}), 
we arrive at the desired estimate \eqref{est:highint}. 
\end{proof}

 Consider a weak solution $u \in W_\loc^{1,p(\cdot)}(\Omega)$  of  \eqref{maineq} with $|F|^{p(\cdot)} \in L_{\loc}^{q}(\Omega)$ for some $q >1$,  where $F=(f_1, f_2, \dots,f_n).$
 Without loss of generality, we may assume that 
\begin{equation}\label{sigma_range}
\sigma_0 \le 4( \gamma_1-1),
\end{equation}
 where $\sigma_0$ is given in Lemma~\ref{lem:Highint}.
 We fix $\Omega' \Subset \Omega$ and  let  
\begin{equation*}
K_{\Omega'}:= \int_{\Omega'} | \nabla u |^{p(x)} +| F |^{p(x)(1+\sigma_0)}\, dx  +1 \ge 1. 
\end{equation*}
We consider $B_{r_0} \subset \Omega'$ with $r_0>0$ satisfying  
\begin{equation}\label{def2:r0}
r_0 \le \min\bigg\{ \frac{c(n, \nu, L, \gamma_1, \gamma_2)}{K_{\Omega'}}, \frac{R}{2}\bigg\} \  \text{ and } \
\omega(2r_0) \le \min\bigg\{ \sqrt{\frac{n+1}{n}} -1,\frac{\sigma_0}{4} \bigg\}.
\end{equation}

Consider a ball $B_{4r}$ with $4r \le r_0$ and $B_{4r} \subset B_{r_0}\subset \Omega' \Subset \Omega$.
 Now we set 
\[
p_1 : = \min_{B_{4r}} p(x) \text{ and } \  p _2: = \max_{B_{4r}} p(x).
\]
Then we have from 
 \eqref{def2:r0} that
\begin{equation}\label{ineq:p_2bdd}
p_2 \le p(x)\bigg( 1+\frac{p_2-p_1}{p_1}\bigg) \le p(x)\bigg( 1+\frac{\omega(8r)}{p_1}\bigg) \le p(x)\big( 1+\omega(8r)\big) \le  p(x)\bigg( 1+\frac{\sigma_0}{4}\bigg),
\end{equation}
for $x \in B_{4r}$.
Let $v \in \big(u+W_0^{1,p_2}(B_{2r})\big) \cap W^{1,p_2}(B_{2r})$ be the unique weak solution to 
\begin{equation}\label{homoprob}
\left\{
	\begin{aligned}
	\sum_{i=1}^n \big(\overline{a_i}_{B_{2r}}|v_{x_i}|^{p_2-2}v_{x_i}\big)_{x_i} = 0\qquad &\text{in} \quad B_{2r},\\
	v=u \qquad &\text{on} \quad \partial B_{2r}.
	\end{aligned}
	\right.
\end{equation}
We note from the standard energy estimate that 
\begin{equation}\label{est:CZDvDu}
\fint_{B_{2r}} | \nabla v|^{p_2}\,dx \le c\fint_{B_{2r}} | \nabla u|^{p_2}\,dx.
\end{equation}
%
%

The following comparison estimates play a crucial role in the proof of the main result.
\begin{lemma}\label{lem:Comp}
Under the above setting, 
let $u \in W^{1,p(\cdot)}(\Omega)$  be a weak solution to \eqref{maineq} and $v \in \big(u+W_0^{1,p_2}(B_{2r})\big) \cap W^{1,p_2}(B_{2r})$ be the unique weak solution to \eqref{homoprob}.
Then we have 
\begin{equation}\label{comest:DuDv}
 \begin{split}
&  \fint_{B_{2r}}|\nabla u - \nabla v|^{p_2}\,dx\\ & \le 
   c \bigg[ \big( \delta+r_0^{\frac{n(\gamma_1-1)}{\gamma_2}}    + r_0^{\frac{n\sigma_0^2}{32}}  \big) 
\fint_{B_{4r}} | \nabla u|^{p(x)}\,dx  +  \Big(\fint_{B_{4r}} |F|^{p(x)(1+\sigma_0)}+1\,dx\Big)^{\frac{1}{1+\sigma_0}} \bigg]
   \end{split}
\end{equation}
and
\begin{equation}\label{comest:Dv}
  \fint_{B_{2r}}  |\nabla v |^{p_2}  \,dx  \le c  \bigg[ 
\fint_{B_{4r}} | \nabla u|^{p(x)}\,dx +  \bigg(\fint_{B_{4r}} |F|^{p(x)(1+\sigma_0)}+1\,dx\bigg)^{\frac{1}{1+\sigma_0}} \bigg]
\end{equation}
for some constant $c = c (n,\nu, L, \gamma_1, \gamma_2) \ge1$. 
\end{lemma}
\begin{proof}
We take $u-v \in W_0^{1,p_2}(B_{2r})$ as the test function in the weak formulations of \eqref{maineq} and \eqref{homoprob} to obtain
\[
\sum_{i=1}^n\fint_{B_{2r}}  a_i(x) |u_{x_i}|^{p(x)-2}u_{x_i} (u-v)_{x_i} \,dx = \sum_{i=1}^n\fint_{B_{2r}} |f_i|^{p(x)-2} f_i (u-v)_{x_i} \,dx
\]
and 
\[
\sum_{i=1}^n\fint_{B_{2r}}  \overline{a_i}_{B_{2r}}|v_{x_i}|^{p_2-2} v_{x_i}(u-v)_{x_i} \,dx =0.
\]
Then we derive that
\begin{equation}\label{est_I1}
\begin{split}
 I_1&:=\sum_{i=1}^n\fint_{B_{2r}} \overline{a_i}_{B_{2r}} (|u_{x_i}|^{p_2-2}u_{x_i}-|v_{x_i}|^{p_2-2}v_{x_i}) (u-v)_{x_i} \,dx \\
& =\sum_{i=1}^n\fint_{B_{2r}} \overline{a_i}_{B_{2r}} |u_{x_i}|^{p_2-2} u_{x_i} (u-v)_{x_i} \,dx\\
& = \sum_{i=1}^n\fint_{B_{2r}} (\overline{a_i}_{B_{2r}}|u_{x_i}|^{p_2-2}u_{x_i}- a_i(x)|u_{x_i}|^{p_2-2}u_{x_i}) (u-v)_{x_i} \,dx \\
& \quad + \sum_{i=1}^n\fint_{B_{2r}} (a_i(x)|u_{x_i}|^{p_2-2}u_{x_i}- a_i(x)|u_{x_i}|^{p(x)-2}u_{x_i}) (u-v)_{x_i}  \,dx\\
& \quad + \sum_{i=1}^n\fint_{B_{2r}} |f_i|^{p(x)-2} f_i (u-v)_{x_i} \,dx \\
&  =: I_2+I_3 +I_4.
\end{split}
\end{equation}
By the elementary inequality:
\[
(|\xi|^{\gamma-2}\xi - |\eta|^{\gamma-2}\eta)\cdot(\xi-\eta) \ge c(\gamma,m) (|\xi|^2+|\eta|^2)^{\frac{\gamma-2}{2}}|\xi-\eta|^2, \quad \forall \xi, \eta \in \R^m,\ \forall \gamma>1,
\]
and by Young's inequality, we deduce that
\begin{equation}\label{est:comDuDv1}
\begin{split}
& \sum_{i=1}^n\fint_{B_{2r}}  |u_{x_i}-v_{x_i}|^{p_2} \,dx \\
 & \le \sum_{i=1}^n\fint_{B_{2r}}\tau  (|u_{x_i}|^2+|v_{x_i}|^2)^{\frac{p_2}{2}}\,dx  +c (\tau)  \sum_{i=1}^n\fint_{B_{2r}}(|u_{x_i}|^2+|v_{x_i}|^2)^{\frac{p_2-2}{2}} |u_{x_i}-v_{x_i}|^{2} \,dx\\
& \le  \sum_{i=1}^n\fint_{B_{2r}}\tau  (|u_{x_i}|^2+|v_{x_i}|^2)^{\frac{p_2}{2}} \,dx + c(\tau) \sum_{i=1}^n\fint_{B_{2r}}  \overline{a_i}_{B_{2r}}\big(|u_{x_i}|^{p_2-2}u_{x_i}-|v_{x_i}|^{p_2-2}v_{x_i}\big) (u_{x_i}-v_{x_i}) \,dx \\
& \le \sum_{i=1}^n\fint_{B_{2r}}\tau  (|u_{x_i}|^2+|v_{x_i}|^2)^{\frac{p_2}{2}} \,dx + c(\tau) I_1 \le \fint_{B_{2r}}\tau  \big( |\nabla u |^{p_2}+|\nabla v|^{p_2} \big) \,dx + c(\tau) I_1
\end{split}
\end{equation}
for any small $\tau \in (0,1)$.

On the other hand, using Assumption~\ref{ass:vanishing} (1) and \eqref{def2:r0}, 
we note that 
\begin{equation}\label{bdd:upx}
 \bigg(\fint_{B_{4r}} | \nabla u|^{p(x)}\,dx\bigg)^{\omega(8r)}\le  \bigg(\fint_{B_{4r}} | \nabla u|^{p(x)}+1\,dx\bigg)^{\omega(8r)} \le  c \bigg(\frac{K_{\Omega'}}{ r^n}\bigg)^{\omega(8r)} \le c \bigg(\frac{1}{8r}\bigg)^{(n+1)\omega(8r)}  \le c
 \end{equation}
 and 
\begin{equation}\label{bdd:Fpx}
\begin{split}
 \bigg(\fint_{B_{4r}} |F|^{p(x)(1+\omega(8r))}+1\,dx\bigg)^{\frac{\omega(8r)}{1+\omega(8r)}}& \le  \bigg(\fint_{B_{4r}} |F|^{p(x)(1+\sigma_0)}+1\,dx\bigg)^{\omega(8r)} \\
 & \le c\bigg(\frac{K_{\Omega'}}{r^n}\bigg)^{\omega(8r)} \le c \bigg(\frac{1}{8r}\bigg)^{(n+1)\omega(8r)}  \le c.
 \end{split} \end{equation}

Applying Lemma~\ref{lem:Highint} with $\rho=2r$ and \eqref{ineq:p_2bdd}, \eqref{bdd:upx} and \eqref{bdd:Fpx}, we then derive
\begin{equation}\label{est:Dubddp2}
\begin{split}
& \fint_{B_{2r}} | \nabla u|^{p_2}\,dx \le \fint_{B_{2r}} | \nabla u|^{p(x)(1+\omega(8r))}+1\,dx  \\
&\le c \bigg( \fint_{B_{4r}} | \nabla u|^{p(x)}\,dx\bigg)^{1+\omega(8r)} + c \fint_{B_{4r}} |F|^{p(x)(1+\omega(8r))}+1\,dx \\
&  \quad  = c  \bigg( \fint_{B_{4r}} | \nabla u|^{p(x)}\,dx\bigg)^{\omega(8r)} \bigg( \fint_{B_{4r}} | \nabla u|^{p(x)}\,dx\bigg)\\
& \qquad  + c\bigg(\fint_{B_{4r}} |F|^{p(x)(1+\omega(8r))}+1\,dx\bigg)^{\frac{\omega(8r)}{1+\omega(8r)}}\bigg(\fint_{B_{4r}} |F|^{p(x)(1+\omega(8r))}+1\,dx\bigg)^{\frac{1}{1+\omega(8r)}}\\
& \le c \fint_{B_{4r}} | \nabla u|^{p(x)}\,dx + c \bigg(\fint_{B_{4r}} |F|^{p(x)(1+\omega(8r))}+1\,dx\bigg)^{\frac{1}{1+\omega(8r)}}\\
& \le c \fint_{B_{4r}} | \nabla u|^{p(x)}\,dx + c \bigg(\fint_{B_{4r}} |F|^{p(x)(1+\sigma_0)}+1\,dx\bigg)^{\frac{1}{1+\sigma_0}},
\end{split}
\end{equation}
where we used H\"older's inequality with \eqref{ineq:p_2bdd} in the last inequality.
 From the previous estimate \eqref{est:Dubddp2} with \eqref{est:CZDvDu}, we obtain  
\begin{equation}\label{est:DvbddDu}
\begin{split}
\fint_{B_{2r}} | \nabla v|^{p_2}\,dx &\le c\fint_{B_{2r}} | \nabla u|^{p_2}\,dx \\
& \le c  \bigg[
\fint_{B_{4r}} | \nabla u|^{p(x)}\,dx + \Big(\fint_{B_{4r}} |F|^{p(x)(1+\sigma_0)}+1\,dx\Big)^{\frac{1}{1+\sigma_0}}\bigg],
\end{split}
\end{equation}
which implies the desired estimate \eqref{comest:Dv}.
Then from \eqref{est_I1} and \eqref{est:comDuDv1}, we discover  
\begin{equation}\label{est:resI1}
\begin{split}
\sum_{i=1}^n\fint_{B_{2r}}  |u_{x_i}-v_{x_i}|^{p_2} \,dx  &\le \tau c \bigg[
\fint_{B_{4r}} | \nabla u|^{p(x)}\,dx + \Big(\fint_{B_{4r}} |F|^{p(x)(1+\sigma_0)}+1\,dx\Big)^{\frac{1}{1+\sigma_0}}\bigg]\\
& \quad + c(\tau) (I_2 + I_3+I_4)
\end{split}
\end{equation}
by taking into account \eqref{est:Dubddp2} and \eqref{est:DvbddDu}.

Now we estimate $I_2$. By Young's inequality, we deduce 
\[
\begin{split}
 I_2 
& \le \sum_{i=1}^n\fint_{B_{2r}} \big| \overline{a_i}_{B_{2r}}-a_i(x)\big| |u_{x_i}|^{p_2-1} |u_{x_i}-v_{x_i}| \,dx \\
& \le \kappa_1 \sum_{i=1}^n\fint_{B_{2r}}   |u_{x_i}-v_{x_i}|^{p_2} \,dx+ c(\kappa_1)\sum_{i=1}^n\fint_{B_{2r}} \big| \overline{a_i}_{B_{2r}}-a_i(x)\big|^{\frac{p_2}{p_2-1}} |u_{x_i}|^{p_2} \,dx\\
& \le  \kappa_1 \sum_{i=1}^n\fint_{B_{2r}}   |u_{x_i}-v_{x_i}|^{p_2} \,dx\\
& \quad + c(\kappa_1)\sum_{i=1}^n\bigg(\fint_{B_{2r}} \big| \overline{a_i}_{B_{2r}}-a_i(x)\big|^{\frac{p_2(1+\frac{\sigma_0}{4})}{(p_2-1)\frac{\sigma_0}{4}}} \,dx \bigg)^{\frac{\frac{\sigma_0}{4}}{1+\frac{\sigma_0}{4}}} \bigg( \fint_{B_{2r}}  |u_{x_i}|^{p_2(1+\frac{\sigma_0}{4})} \,dx\bigg)^{\frac{1}{1+\frac{\sigma_0}{4}}}\\
& \le \kappa_1 \sum_{i=1}^n\fint_{B_{2r}}   |u_{x_i}-v_{x_i}|^{p_2} \,dx + c(\kappa_1) \delta^{\frac{p_2}{p_2-1}} \sum_{i=1}^n \bigg( \fint_{B_{2r}}  |u_{x_i}|^{p_2(1+\frac{\sigma_0}{4})} \,dx\bigg)^{\frac{1}{1+\frac{\sigma_0}{4}}}
\end{split}
\]
for any small $\kappa_1 \in (0,1)$, by applying Assumption~\ref{ass:vanishing}(2).
For the last term, it follows from Lemma~\ref{lem:Highint} with $\rho=2r$ and \eqref{ineq:p_2bdd}, \eqref{bdd:upx}, and \eqref{bdd:Fpx}  that 
\begin{equation}\label{est:highint-u0}
\begin{split}
&\sum_{i=1}^n\bigg(\fint_{B_{2r}} | u_{x_i}|^{p_2(1+\frac{\sigma_0}{4})} \,dx\bigg)^{\frac{1}{1+\frac{\sigma_0}{4}}}\\
& \le \sum_{i=1}^n\bigg(\fint_{B_{2r}} | u_{x_i}|^{p(x) (1+\omega(8r)) \big(1+ \frac{\sigma_0}{4}\big)} +1\,dx\bigg)^{\frac{1}{1+\frac{\sigma_0}{4}}} \\
& \le c   \bigg(\fint_{B_{4r}} | \nabla u |^{p(x)} \,dx+1\bigg)^{1+\omega(8r)} + c \bigg(\fint_{B_{4r}} | F |^{p(x) (1+\omega(8r)) \big(1+ \frac{\sigma_0}{4}\big)}\,dx+1\bigg)^{\frac{1}{1+\frac{\sigma_0}{4}}} \\
& \le    c\bigg(\fint_{B_{4r}} | \nabla u |^{p(x)} \,dx+1\bigg)\bigg(\fint_{B_{4r}} | \nabla u |^{p(x)} \,dx+1\bigg)^{\omega(8r)} \\
& \quad + c \bigg(\fint_{B_{4r}} | F |^{p(x)(1+\sigma_0)} \,dx+1\bigg)^{\frac{1}{1+\sigma_0}} \bigg(\fint_{B_{4r}} | F |^{p(x)(1+\sigma_0)} \,dx+1\bigg)^{  \frac{\omega(8r)}{1+\sigma_0}}   \\ 
& \le c 
\fint_{B_{4r}} | \nabla u|^{p(x)}\,dx + c \bigg(\fint_{B_{4r}} |F|^{p(x)(1+\sigma_0)}+1\,dx\bigg)^{\frac{1}{1+\sigma_0}}, 
\end{split} 
\end{equation}
where we used H\"older's inequality in the second-to-last inequality.
In turn, we obtain
\begin{equation}\label{est:resI2}
\begin{split}
I_2 
& \le \kappa_1 \sum_{i=1}^n\fint_{B_{2r}}   |u_{x_i}-v_{x_i}|^{p_2} \,dx   + c(\kappa_1) \delta \bigg[  
\fint_{B_{4r}} | \nabla u|^{p(x)}\,dx +  \bigg(\fint_{B_{4r}} |F|^{p(x)(1+\sigma_0)}+1\,dx\bigg)^{\frac{1}{1+\sigma_0}}\bigg] 
 \end{split}
\end{equation}
for any small $\kappa_1 \in (0,1)$.

Next we estimate $I_3$. We derive
\[
\begin{split}
 I_3 
& \le  \sum_{i=1}^n\fint_{B_{2r}}  L|u_{x_i}|^{p(x)-1}  \big| |u_{x_i}|^{p_2-p(x)}-1\big| |u_{x_i}-v_{x_i}| \,dx \\
& \le \kappa_2 \sum_{i=1}^n\fint_{B_{2r}}   |u_{x_i}-v_{x_i}|^{p_2} \,dx + c(\kappa_2)\sum_{i=1}^n\fint_{B_{2r}}  L^{\frac{p_2}{p_2-1}}|u_{x_i}|^{\frac{p_2(p(x)-1)}{p_2-1}}  \big| |u_{x_i}|^{p_2-p(x)}-1\big|^{\frac{p_2}{p_2-1}} \,dx
\end{split}
\]
for any small $\kappa_2 \in (0,1)$.
In order to estimate the last term above,  we split $B_{2r}$ into three regions $E^i_1, E^i_2$ and $E^i_3$ defined by 
\begin{align*}
E^i_1&:=  B_{2r} \cap \{ 0 \le |u_{x_i}| \le |B_r|^{\frac1{p_1}} \}, \\
E^i_2&:= B_{2r} \cap \{ |B_r|^{\frac1{p_1}} < |u_{x_i}| \le |B_r|^{-\frac{1+\epsilon_0}{p_1}} \}, \\
E^i_3&:=  B_{2r} \cap \{  |u_{x_i}| > |B_r|^{-\frac{1+\epsilon_0}{p_1}} \}
\end{align*}
where $\epsilon_0:=\frac{\sigma_0}{8}$, since $|u_{x_i}| \ge 0$ for $x \in B_{2r}$. We note from \eqref{sigma_range} that 
$
\epsilon_0 \le \frac12 (\gamma_1-1) \le  \frac12 (p_1-1) < p_1-1
$
and so 
$
\frac{1+\epsilon_0}{p_1} \in (0,1).
$
For the set $E^i_1$, we derive that 
\[
\begin{split}
&\sum_{i=1}^n\fint_{B_{2r}}  |u_{x_i}|^{\frac{p_2(p(x)-1)}{p_2-1}}  \big| |u_{x_i}|^{p_2-p(x)}-1\big|^{\frac{p_2}{p_2-1}}  \chi_{E^i_1}\,dx \\
&=\sum_{i=1}^n \fint_{B_{2r}}  \big| |u_{x_i}|^{p_2-1}  - |u_{x_i}|^{p(x)-1} \big|^{\frac{p_2}{p_2-1}}  \chi_{E^i_1}\,dx\\
& \le \sum_{i=1}^n \fint_{B_{2r}}  |u_{x_i}|^{\frac{p_2(p_1-1)}{p_2-1}}  \chi_{E^i_1}\,dx \le cr^{\frac{n(\gamma_1-1)}{\gamma_2}}. 
\end{split}
\]
By the mean value theorem, $e^t - 1 \le e^t t$. Then 
in the set $E^i_2$, when $1 \le  |u_{x_i}| \le |B_r|^{-\frac{1+\epsilon_0}{p_1}} $,
\[
\begin{split}
 &\big| |u_{x_i}|^{p_2-p(x)}-1\big|  =  |u_{x_i}|^{p_2-p(x)}-1\le |B_r|^{-\frac{(p_2-p_1)(1+\epsilon_0)}{p_1}}-1 \\
 &\quad \le r^{-\frac{n(1+\epsilon_0)\omega(8r)}{\gamma_1}}-1 = e^{\frac{n(1+\epsilon_0)}{\gamma_1} \omega(8r) \ln (1/r)} -1\le  \frac{n(1+\epsilon_0)}{\gamma_1}  e^{\frac{n(1+\epsilon_0)}{\gamma_1} \omega(8r) \ln (1/r)} \omega(8r) \ln (1/r).
\end{split}
\]
Similarly, when $ |B_r|^{\frac1{p_1}}   <  |u_{x_i}| < 1$,
\[
\begin{split}
 &\big| |u_{x_i}|^{p_2-p(x)}-1\big|  =  1-|u_{x_i}|^{p_2-p(x)} \le 1-|B_r|^{\frac{p_2-p_1}{p_1}} = |B_r|^{\frac{p_2-p_1}{p_1}} \bigg( |B_r|^{-\frac{p_2-p_1}{p_1}} -1\bigg)\\
 &\quad \le |B_r|^{-\frac{p_2-p_1}{p_1}} -1
 \le  \frac{n}{\gamma_1}  e^{\frac{n}{\gamma_1} \omega(8r) \ln (1/r)} \omega(8r) \ln (1/r).
\end{split}
\]
Then by Assumption~\ref{ass:vanishing}(1),  
we obtain that
\[
\begin{split}
\sum_{i=1}^n\fint_{B_{2r}}  |u_{x_i}|^{\frac{p_2(p(x)-1)}{p_2-1}}  \big| |u_{x_i}|^{p_2-p(x)}-1\big|^{\frac{p_2}{p_2-1}}  \chi_{E^i_2}\,dx 
 &\le c \delta \sum_{i=1}^n \fint_{B_{2r}}  |u_{x_i}|^{\frac{p_2(p(x)-1)}{p_2-1}}   \chi_{E^i_2}\,dx\\
 & \le c \delta  \sum_{i=1}^n\fint_{B_{2r}}  |u_{x_i}|^{p(x)} +1\,dx,
 \end{split}
\]
from the fact that
$
\frac{p_2(p(x)-1)}{p_2-1} \le p(x)
$
since $p_2 \ge p(x)$ for $x \in B_{2r}$.

In the set $E^i_3$, we see that $|u_{x_i}| > |B_r|^{-\frac{1+\epsilon_0}{p_1}} \ge |B_r|^{-\frac{1+\epsilon_0}{p_2}}>1$. Then we derive that 
\[
\begin{split}
& \sum_{i=1}^n\fint_{B_{2r}}  |u_{x_i}|^{\frac{p_2(p(x)-1)}{p_2-1}}  \big| |u_{x_i}|^{p_2-p(x)}-1\big|^{\frac{p_2}{p_2-1}}  \chi_{E^i_3}\,dx\\
&  =\sum_{i=1}^n \fint_{B_{2r}}  \big| |u_{x_i}|^{p_2-1}  - |u_{x_i}|^{p(x)-1} \big|^{\frac{p_2}{p_2-1}}  \chi_{E^i_3}\,dx\\
& \le \sum_{i=1}^n\fint_{B_{2r}}  |u_{x_i}|^{p_2}  \chi_{E^i_3}\,dx \le  \sum_{i=1}^n \fint_{B_{2r}}  |u_{x_i}|^{p_2} \big(  |u_{x_i}| |B_r|^{\frac{1+\epsilon_0}{p_2}}\big)^{ \frac{p_2\sigma_0}{4}}  \,dx  \\
&\le  |B_r|^{\frac{(1+\epsilon_0)\sigma_0}{4}}  \sum_{i=1}^n \fint_{B_{2r}} |u_{x_i}|^{p_2(1+\frac{\sigma_0}{4})} \,dx \\
&=  |B_r|^{\frac{(1+\epsilon_0)\sigma_0}{4}}   \sum_{i=1}^n \bigg(   \fint_{B_{2r}} |u_{x_i} |^{p_2(1+\frac{\sigma_0}{4})} \,dx \bigg)^{\frac{1}{1+\frac{\sigma_0}{4}}}\bigg(  \fint_{B_{2r}} |u_{x_i} |^{p_2(1+\frac{\sigma_0}{4})} \,dx \bigg)^{\frac{\frac{\sigma_0}{4}}{1+\frac{\sigma_0}{4}}}\\
& \le  c r^{\frac{n(1+\epsilon_0)\sigma_0}{4}}  \bigg[
\fint_{B_{4r}} | \nabla u|^{p(x)}\,dx \\
& \quad \qquad\qquad\qquad+ c \bigg(\fint_{B_{4r}} |F|^{p(x)(1+\sigma_0)}+1\,dx\bigg)^{\frac{1}{1+\sigma_0}}\bigg]   \sum_{i=1}^n \bigg(  \fint_{B_{2r}} |u_{x_i} |^{p_2(1+\frac{\sigma_0}{4})} \,dx \bigg)^{\frac{\frac{\sigma_0}{4}}{1+\frac{\sigma_0}{4}}}, \\
& \le c r^{\frac{n\epsilon_0\sigma_0}{4}}  \bigg[
\fint_{B_{4r}} | \nabla u|^{p(x)}\,dx + c \Big(\fint_{B_{4r}} |F|^{p(x)(1+\sigma_0)}+1\,dx\Big)^{\frac{1}{1+\sigma_0}}\bigg].
\end{split}
\] 
Here, in the second-to-last inequality, we used \eqref{est:highint-u0} 
and in the last inequality, we applied   
\[
\begin{split}
&\sum_{i=1}^n\bigg(\fint_{B_{2r}} | u_{x_i}|^{p_2(1+\frac{\sigma_0}{4})} \,dx\bigg)^{\frac{\frac{\sigma_0}{4}}{1+\frac{\sigma_0}{4}}}\\
&  \le c \bigg[ \fint_{B_{4r}} | \nabla u |^{p(x)} \,dx+1  +  \bigg(\fint_{B_{4r}} | F |^{p(x)(1+\sigma_0)} \,dx+1\bigg)^{\frac{1}{1+\sigma_0}}   \bigg]^{\frac{\sigma_0}{4}}  \le c \bigg( \frac{K_{\Omega'}}{r^n}   \bigg)^{\frac{\sigma_0}{4}} \le c r^{-\frac{n\sigma_0}{4}},
\end{split} 
\]
which follows in the same way as in the proof of \eqref{est:highint-u0}.

Therefore, combining the above estimates over the sets $E^i_1, E^i_2$, and $E^i_3$, we obtain 
\begin{equation}\label{est:resI3}
\begin{split}
 I_3 
 & \le  \kappa_2 \sum_{i=1}^n\fint_{B_{2r}}   |u_{x_i}-v_{x_i}|^{p_2} \,dx \\
 & \quad + c(\kappa_2)  c  \big( r^{\frac{n(\gamma_1-1)}{\gamma_2}} +  \delta + r^{\frac{n\sigma_0^2}{32}}  \big) \bigg[
\fint_{B_{4r}} | \nabla u|^{p(x)}\,dx + c \bigg(\fint_{B_{4r}} |F|^{p(x)(1+\sigma_0)}+1\,dx\bigg)^{\frac{1}{1+\sigma_0}}\bigg]. 
  \end{split}
\end{equation}


Now we estimate $I_4$.
Using H\"older's inequality,  we obtain that
\begin{equation}\label{est:resI4}
 \begin{split}
 I_4 &\le \sum_{i=1}^n\fint_{B_{2r}} |f_i|^{p(x)-1} |u_{x_i}-v_{x_i}| \,dx\\
 & \le \sum_{i=1}^n\bigg( \fint_{B_{2r}}  \big| f_i\big|^{\frac{(p(x)-1)p_2}{p_2-1}} \,dx\bigg)^{\frac{p_2-1}{p_2}}\bigg( \fint_{B_{2r}}   |u_{x_i}-v_{x_i}|^{p_2} \,dx\bigg)^{\frac{1}{p_2}}\\
  & \le \sum_{i=1}^n\bigg( \fint_{B_{2r}}  \big| f_i\big|^{p(x)} +1\,dx\bigg)^{\frac{p_2-1}{p_2}}\bigg( \fint_{B_{2r}}   |u_{x_i}-v_{x_i}|^{p_2} \,dx\bigg)^{\frac{1}{p_2}}\\
 & \le   c(\kappa_3)\fint_{B_{2r}}  | F |^{p(x)} +1\,dx + \kappa_3 \sum_{i=1}^n \fint_{B_{2r}}   |u_{x_i}-v_{x_i}|^{p_2} \,dx\\
 & \le c(\kappa_3)  \bigg(  \fint_{B_{2r}}  | F |^{p(x)(1+\sigma_0)} +1\,dx\bigg)^{\frac{1}{1+\sigma_0}} + \kappa_3 \sum_{i=1}^n \fint_{B_{2r}}   |u_{x_i}-v_{x_i}|^{p_2} \,dx\\
 \end{split}
\end{equation}
for any small $\kappa_3 \in (0,1)$, 
from the fact that
$
\frac{(p(x)-1)p_2}{p_2-1} \le p(x)$
since $p_2 \ge p(x)$ for $x \in B_{2r}$.

Inserting \eqref{est:resI2}, \eqref{est:resI3} and \eqref{est:resI4} into \eqref{est:resI1}, we arrive at
\[
 \begin{split}
&  \sum_{i=1}^n\fint_{B_{2r}}  |u_{x_i}-v_{x_i}|^{p_2} \,dx \\
& \le 
 c(\tau)\kappa \sum_{i=1}^n\fint_{B_{2r}} |u_{x_i}-v_{x_i}|^{p_2} \,dx +  c(k, \tau)c_0 \big(\tau  +    r^{\frac{n(\gamma_1-1)}{\gamma_2}} +  \delta + r^{\frac{n\sigma_0^2}{32}}  \big) 
\fint_{B_{4r}} | \nabla u|^{p(x)}\,dx \\
 & \quad + c(\kappa,\tau) c_0  \Big(\fint_{B_{4r}} |F|^{p(x)(1+\sigma_0)}+1\,dx\Big)^{\frac{1}{1+\sigma_0}}
   \end{split}
\]
for some constant $c_0= c_0(n, \nu, L, \gamma_1, \gamma_2)>0$ and for any small $\tau, \kappa \in (0,1)$. 
%
%
Consequently, choosing $\tau$ and $\kappa$ so small that
$ \tau \le   r_0^{\frac{n(\gamma_1-1)}{\gamma_2}} + r_0^{\frac{n\sigma_0^2}{32}} $ and  $c(\tau)\kappa \le \frac12$,
 we obtain the first desired estimate in \eqref{comest:DuDv}.
This completes the proof.
\end{proof}

We also need the Lipschitz regularity for a weak solution to the limiting problem \eqref{homoprob}.
\begin{lemma}\label{lem:vLip}
Under the assumptions of Lemma~\ref{lem:Comp},
we have $\nabla v \in L^{\infty}(B_r)$ with the estimate
\begin{equation}\label{est:vLip}
\| \nabla v \|^{p_2}_{L^{\infty}(B_{r})} \le c \fint_{B_{2r}} |\nabla v |^{p_2}\,dx \le c  \bigg[ 
\fint_{B_{4r}} | \nabla u|^{p(x)}\,dx +  \bigg(\fint_{B_{4r}} |F|^{p(x)(1+\sigma_0)}+1\,dx\bigg)^{\frac{1}{1+\sigma_0}} \bigg],
\end{equation}
for some constant $c = c (n,\nu, L, \gamma_1, \gamma_2) \ge 1$. 
\begin{proof}
Let $B_{t} := B_{t}(x_0) \subset B_{2r}$ for $x_0=(x^0_1, \dots, x^0_n) \in \R^n$ and $t >0$.
Let us consider the weak solution $v$ to 
\[
\sum_{i=1}^n \big(\overline{a_i}_{B_{2r}}|v_{x_i}|^{p_2-2}v_{x_i}\big)_{x_i} = 0 \quad \text{ in } B_{2r}.
\]
For simplicity, we write $\overline{a_i}_{B_{2r}} = \bar {a}_i$. 
We define \[ y := A x, \quad 
w(y) := v(x)=v(A^{-1}y)
\]
where $A$ is the diagonal matrix given by 
$
A := \mathrm{diag}\big(\bar a_1^{-1/p_2},\dots,\bar a_n^{-1/p_2}\big).
$
We note that 
\[
\begin{aligned}
\big(\bar a_i |v_{x_i}|^{p_2-2}v_{x_i}\big)_{x_i}
&= \bar a_i\,\partial_{x_i}
\Big( \bar a_i^{-(p_2-1)/p_2}|w_{y_i}|^{p_2-2}w_{y_i} \Big)= \partial_{y_i}\big(|w_{y_i}|^{p_2-2}w_{y_i}\big),
\end{aligned}
\]
and so summing over $i=1,\dots,n$, we observe that $w$ solves
\[
\sum_{i=1}^n \big(|w_{y_i}|^{p_2-2}w_{y_i}\big)_{y_i}=0 \quad\text{in } E_t,
\]
where
\[
E_t := A(B_t(x_0))
= \Big\{ y\in\mathbb{R}^n :
\sum_{i=1}^n \bar a_i^{2/p_2}(y_i-y_i^0)^2 < t^2 \Big\}
\text{ and }
   A x_0 
   = (y^0_1, \dots, y^0_n)=:y_0.
\]
Letting $ \rho := \frac{t}{\max_i \bar a_i^{1/p_2}},$ we notice that 
$
B_{\rho}(y_0) \subset E_t.
$ 

Applying Lemma~\ref{lem:Lip}, we obtain that $\nabla w \in L^{\infty}(B_{\rho/2}(y_0))$ with the estimate
\begin{equation}\label{eq:wLip}
\| \nabla w \|_{L^{\infty}(B_{\rho/2}(y_0))} \le c \bigg(\fint_{B_{\rho}(y_0)} |\nabla w |^{p_2}\,dy\bigg)^{\frac1{p_2}}
\end{equation}
for some $c = c(n,p_2)>0$.
Here, we note that $B_{s}(x_0) \subset A^{-1}(B_{\rho/2}(y_0)) \subset A^{-1}(B_{\rho}(y_0))  \subset  A^{-1}(E_t)\subset  B_{t}(x_0)$, where \[
s := \frac{t \min_i \bar a_i^{1/p_2}} {2 \max_i \bar a_i^{1/p_2} }. 
\]

We now transfer \eqref{eq:wLip} back to the $x$-variables.
Since $\nabla v(x)=A\nabla w(y)$ with $y=Ax$, we get
\[
\|\nabla v\|_{L^\infty\big(A^{-1}(B_{\rho/2}(y_0))\big)}
\le \big(\min_i \bar a_i\big)^{-1/p_2}\,\|\nabla w\|_{L^\infty(B_{\rho/2}(y_0))}.
\]
Moreover, by the change of variables $y=Ax$ (so $dy=|\det A|\,dx$), we have
\[
\begin{aligned}
& \fint_{B_\rho(y_0)} |\nabla w|^{p_2}\,dy
=\frac{|\det A|}{|B_\rho|}\int_{A^{-1}(B_\rho(y_0))} |A^{-1}\nabla v(x)|^{p_2}\,dx \\
&\quad \le \frac{|\det A|\max_i \bar a_i}{|B_\rho|} \int_{B_t(x_0)} |\nabla v(x)|^{p_2}\,dx   \\
& \quad \le  \frac{c(n) |\det A|  t^n \max_i  \bar a_i}{\rho^n} \fint_{B_t(x_0)} |\nabla v(x)|^{p_2}\,dx =   \frac{ c\big(\max_i \bar a_i\big)^{1+n/p_2}}{\big(\min_i \bar a_i\big)^{n/p_2}}\,\fint_{B_t(x_0)} |\nabla v(x)|^{p_2}\,dx.
\end{aligned}
\]
Combining this with \eqref{eq:wLip} yields
\[
\begin{aligned}
\|\nabla v\|_{L^\infty(B_s(x_0))}
&\le  c(n,p_2) \bigg( \frac{ \max_i \bar a_i}{\min_i \bar a_i}\bigg)^{\frac{p_2+n}{p_2^2}}\,\bigg( \fint_{B_t(x_0)} |\nabla v(x)|^{p_2}\,dx\bigg)^{\frac{1}{p_2}}.
\end{aligned}
\] 
Applying the standard covering argument, we arrive at 
\[
\|\nabla v\|_{L^\infty(B_r)}
\le  c \bigg( \fint_{B_{2r}} |\nabla v(x)|^{p_2}\,dx\bigg)^{\frac{1}{p_2}}.
\]

Hence, applying \eqref{comest:Dv}, we conclude the desired estimate \eqref{est:vLip}.
\end{proof}

%
\end{lemma}

\begin{remark}
The orthotropic scaling $y=Ax$ normalizes the frozen-coefficient operator but deforms Euclidean balls into ellipsoids, so the resulting Lipschitz estimate necessarily depends on the anisotropy ratio $\max_i \bar a_i/\min_i \bar a_i$ (or $L/\nu$).
\end{remark}

%
%


\section{Gradient estimates}\label{sect:proofCZ}

This section is devoted to proving our main results in Theorem~\ref{mainthm}. We employ the standard approach introduced by Acerbi and Mingione in \cite{AceMin07}.

\begin{proof}[Proof of Theorem~\ref{mainthm}] 

{\bf Step 1.}
Consider a ball $B_{2r}$ with $2r \le r_0$ and $B_{2r} \subset B_{r_0}\subset \Omega' \Subset \Omega$.
We choose $r_0$ sufficiently small so that \eqref{def2:r0} holds, as in the previous section. Let $\delta_1 \in(0,1)$ be a small constant. We note that $\delta_1, \delta, r_0$ will be determined  when deriving \eqref{est:phiphik}.

We then define
\begin{equation}\label{def:lambda0}
 \lambda_0 := \fint_{B_{2r}} |\nabla u|^{p(x)}\,dx + \frac{1}{\delta_1} \bigg(\fint_{B_{2r}} |F|^{p(x)(1+\sigma_0)}\,dx +1\bigg)^{\frac{1}{1+\sigma_0}} \ge 1,
\end{equation}
and for $\rho\in (0, 2r]$ and $\lambda>0$,
\[
E(\lambda, \rho)=E(\lambda, B_\rho) := \{ x \in B_\rho :  |\nabla u(x)|^{p(x)}> \lambda\}.
\]

Fix any $\tau_1, \tau_2$ with $1\le \tau_1 < \tau_2 \le 2$,
and let $\lambda >0$ satisfy 
\begin{equation}\label{alpha}
\lambda > \left( \frac{40}{\tau_2 - \tau_1}\right)^n \lambda_0 =: \alpha\lambda_0.
\end{equation}
We have that $B_{r}\subset B_{\tau_1 r } \subset B_{\tau_2 r} \subset B_{2r}$. Moreover, for every $y \in E(\lambda, \tau_1 r)$ and every $\rho \in (0,(\tau_2-\tau_1)r]$, we note that $B_{\rho}(y) \subset  B_{2r}$. 
Then for any $\rho \in \big[ \frac{(\tau_2 - \tau_1)r}{20}, (\tau_2-\tau_1)r\big]$, we obtain 
\[
\begin{split}
&\fint_{B_{\rho}(y)} |\nabla u|^{p(x)}\,dx + \frac{1}{\delta_1} \bigg(\fint_{B_{\rho}(y)} |F|^{p(x)(1+\sigma_0)}\,dx \bigg)^{\frac{1}{1+\sigma_0}}\\
& 
\le \bigg(\frac{2r}{\rho}\bigg)^n \bigg[ \fint_{B_{2r}} |\nabla u|^{p(x)}\,dx + \frac{1}{\delta_1} \bigg(\fint_{B_{2r}} |F|^{p(x)(1+\sigma_0)}\,dx \bigg)^{\frac{1}{1+\sigma_0}} \bigg]
\le \left( \frac{40}{\tau_2 - \tau_1}\right)^n \lambda_0< \lambda,
\end{split}
\]
where we used  \eqref{def:lambda0} and \eqref{alpha}.

On the other hand, the Lebesgue differentiation theorem implies that,  for almost every $y \in E(\lambda, \tau_1 r)$,
\[
\lim_{\rho \rightarrow 0}  \bigg[ \fint_{B_{\rho}(y)} |\nabla u|^{p(x)}\,dx + \frac{1}{\delta_1} \bigg(\fint_{B_{\rho}(y)} |F|^{p(x)(1+\sigma_0)}\,dx \bigg)^{\frac{1}{1+\sigma_0}}\bigg] > \lambda.
\]

Since the quantity inside the brackets is continuous with respect to $\rho$, we have that for a.e. $y \in E(\lambda, \tau_1 r)$, there exists $\rho_y \in \big(0,  \frac{(\tau_2-\tau_1)r}{20}\big)$ such that
\[
\fint_{B_{\rho_y}(y)} |\nabla u|^{p(x)}\,dx + \frac{1}{\delta_1} \bigg(\fint_{B_{\rho_y}(y)} |F|^{p(x)(1+\sigma_0)}\,dx \bigg)^{\frac{1}{1+\sigma_0}} = \lambda
\]
and
\[
\fint_{B_{\rho}(y)} |\nabla u|^{p(x)}\,dx + \frac{1}{\delta_1} \bigg(\fint_{B_{\rho}(y)} |F|^{p(x)(1+\sigma_0)}\,dx \bigg)^{\frac{1}{1+\sigma_0}} < \lambda, \ \forall \rho \in (\rho_y, (\tau_2-\tau_1)r].
\]

By applying the Vitali covering lemma, 
for every $\lambda > \alpha\lambda_0 >1$, 
there exists a countable pairwise disjoint family of balls $\{ B_{\rho_k}(y^k)\}_{k=1}^{\infty}$ with $y^k \in E(\lambda, \tau_1 r)$ and $\rho_{k} \in (0, \frac{(\tau_2-\tau_1)r}{20})$ such that
\[
E(\lambda, \tau_1 r) \setminus \mathcal N \subset \bigcup_{k=1}^{\infty} B_{5\rho_k}(y^k) \,  
\]
for some measure zero set $\mathcal N$. Moreover, we have
\begin{equation}\label{covering1}
\fint_{B_{\rho_k}(y^k)}|\nabla u|^{p(x)} \,dx +
\frac{1}{\delta_1} \bigg( \fint_{B_{\rho_k}(y^k)} |F|^{p(x)(1+\sigma_0)} \,dx\bigg)^{\frac{1}{1+\sigma_0}} = \lambda,
\end{equation}
and, for any $ \rho \in ( \rho_k, (\tau_2-\tau_1)r]$,
\begin{equation}\label{covering2}
\fint_{B_{\rho}(y^k)}|\nabla u|^{p(x)} \,dx 
+\frac{1}{\delta_1} \bigg( \fint_{B_{\rho}(y^k)} |F|^{p(x)(1+\sigma_0)} \,dx\bigg)^{\frac{1}{1+\sigma_0}} <\lambda.
\end{equation}

For simplicity, we write 
\[
E_{k}(\tilde{\lambda}) := \{x \in B_{\rho_k}(y^k):  |\nabla u(x)|^{p(x)}  > \tilde{\lambda}\}
\]
and
\[
H_{k}(\tilde{\lambda}) := \{x \in B_{\rho_k}(y^k):  |F(x)|^{p(x)} > \tilde{\lambda}\}.
\]
By \eqref{covering1}, at least one of the following inequalities holds:
\[
\fint_{B_{\rho_k}(y^k)}|\nabla u|^{p(x)} \,dx \ge \frac{\lambda}{2}  \ \text{ or } \ \frac{1}{\delta_1} \bigg( \fint_{B_{\rho_k}(y^k)} |F|^{p(x)(1+\sigma_0)} \,dx\bigg)^{\frac{1}{1+\sigma_0}} \ge \frac{\lambda}{2}.
\]
Then we derive that
\[
\big|B_{\rho_k}(y^k)\big| \le \frac{2}{\lambda} \int_{B_{\rho_k}(y^k)}|\nabla u|^{p(x)} \,dx \le   \frac{2}{\lambda} \int_{E_{k}(\lambda/4)}|\nabla u|^{p(x)} \,dx  + \frac12 \big|B_{\rho_k}(y^k)\big|
\]
or 
\[
\begin{split}
\big|B_{\rho_k}(y^k)\big| &\le  \bigg(\frac2{\lambda\delta_1}\bigg)^{1+\sigma_0}  \int_{B_{\rho_k}(y^k)} |F|^{p(x)(1+\sigma_0)} \,dx \\
&\le  \bigg(\frac2{\lambda\delta_1}\bigg)^{1+\sigma_0}  \int_{H_k(\lambda\delta_1/4)} |F|^{p(x)(1+\sigma_0)} \,dx + \frac1{2^{1+\sigma_0}}\big|B_{\rho_k}(y^k)\big|,
\end{split}\]
and hence we conclude
\begin{equation}\label{est:ball}
\big|B_{\rho_k}(y^k)\big|  \le   4^{1+\sigma_0} \bigg[ \frac{1}{\lambda} \int_{E_{k}(\lambda/4)}|\nabla u|^{p(x)} \,dx  + \frac{1}{(\lambda\delta_1)^{1+\sigma_0}} \int_{H_k(\lambda\delta_1/4)} |F|^{p(x)(1+\sigma_0)} \,dx\bigg].
\end{equation}

{\bf Step 2.}
Let $\epsilon \in (0,1)$.  
For each $k$, by applying 
Lemmas~\ref{lem:Comp} and \ref{lem:vLip} with $r=5\rho_k$ and \eqref{covering2}, 
one can find $v^k \in \big(u+W_0^{1,p^k_2}(B_{10\rho_k}(y^k))\big) \cap W^{1,\infty}(B_{10\rho_k}(y^k))$ that is the weak solution to 
 \[
\left\{
	\begin{aligned}
	\sum_{i=1}^n \big(\overline{a_i}_{B_{10\rho_k}(y^k)}|v^k_{x_i}|^{p^k_2-2}v^k_{x_i}\big)_{x_i} = 0\qquad &\text{in} \quad B_{10\rho_k}(y^k),\\
	v^k=u\qquad &\text{on} \quad \partial B_{10\rho_k}(y^k),
	\end{aligned}
	\right.
\]
satisfying 
\begin{equation}\label{comest:DuDv_k}
 \begin{split}
& \fint_{B_{10\rho_k}(y^k)}|\nabla u- \nabla v^k|^{p^k_2}\,dx\\
& \le 
   c \bigg[ \big( \delta+r_0^{\frac{n(\gamma_1-1)}{\gamma_2}}    + r_0^{\frac{n\sigma_0^2}{32}}  \big) 
\fint_{B_{20\rho_k}(y^k)} | \nabla u|^{p(x)}\,dx  +  \Big(\fint_{B_{20\rho_k}(y^k)} |F|^{p(x)(1+\sigma_0)}+1\,dx\Big)^{\frac{1}{1+\sigma_0}} \bigg]\\
&  \le c_0 \big( \delta+r_0^{\frac{n(\gamma_1-1)}{\gamma_2}}    + r_0^{\frac{n\sigma_0^2}{32}} +\delta_1  \big)  \lambda =: c_0 \epsilon \lambda
    \end{split}
\end{equation} 
and
\begin{equation}\label{est:vkLip}
 \begin{split}
\| \nabla v^k\|^{p^k_2}_{L^{\infty}(B_{5\rho_k}(y^k))} &\le c_1 \bigg[ 
\fint_{B_{20\rho_k}(y^k)} | \nabla u|^{p(x)}\,dx +  \bigg(\fint_{B_{20\rho_k}(y^k)} |F|^{p(x)(1+\sigma_0)}+1\,dx\bigg)^{\frac{1}{1+\sigma_0}} \bigg]\\
& \le c_1 \lambda
   \end{split}
\end{equation} 
for some constants $c_0, c_1 \ge 1$ depending on $n,\nu, L, \gamma_1$, and  $\gamma_2$, where $p^k_2 := \max_{x \in B_{20\rho_k}(y^k)} p(x)$ and $\epsilon:= \delta+r_0^{\frac{n(\gamma_1-1)}{\gamma_2}}    + r_0^{\frac{n\sigma_0^2}{32}} +\delta_1$.
%

Let $K := 2 c_1>1$. We see that
\[
E(K\lambda, \tau_1 r) \setminus \mathcal N \subset E(\lambda, \tau_1 r)  \setminus \mathcal N \subset \bigcup_{k=1}^{\infty} B_{5\rho_k}(y^k) \subset B_{\tau_2 r}.
\]
We apply \eqref{est:vkLip} to discover that
for every $x \in B_{5\rho_k}(y^k) \cap E(K\lambda, \tau_1 r)$, 
\[
\begin{aligned}
 |\nabla u |^{p^k_2} &\le 2^{p^k_2-1}\Big( |\nabla u -\nabla v^k|^{p^k_2} +|\nabla v^k|^{p^k_2} \Big)
\\
&\le 2^{p^k_2-1}\Big( |\nabla u -\nabla v^k|^{p^k_2} + \frac12 K\lambda\Big)
= 2^{p^k_2-1}  |\nabla u -\nabla v^k|^{p^k_2}+ \frac12 K\lambda\\
& \le 2^{p^k_2-1}  |\nabla u -\nabla v^k|^{p^k_2}+ \frac12  |\nabla u|^{p^k_2} 
\end{aligned}
\]
where we used the fact that $1 < K\lambda< |\nabla u|^{p(x)} \le |\nabla u|^{p^k_2} $. 
Then it follows that  
\[
1 < K\lambda < |\nabla u |^{p(x)} \le |\nabla u |^{p^k_2} 
 \le 2^{p^k_2}  |\nabla u -\nabla v^k|^{p^k_2}  
\le 2^{\gamma_2}  |\nabla u -\nabla v^k|^{p^k_2}.
\]
Consequently, according to \eqref{est:ball} and \eqref{comest:DuDv_k},
we arrive at
\begin{equation}\label{est:DuDvkLambda}
\begin{aligned}
&\int_{E(K\lambda, \tau_1 r) }  |\nabla u|^{p(x)}\,dx  \le \sum_{k=1}^{\infty} \int_{B_{5\rho_k}(y^k) \cap E(K\lambda, \tau_1 r)} |\nabla u|^{p(x)}\, dx\\
& \quad \le c \sum_{k=1}^{\infty} \big|B_{5\rho_k}(y^k)\big|  \fint_{B_{5\rho_k}(y^k) }  |\nabla u- \nabla v^k|^{p^k_2}\,dx \le c \epsilon \lambda \sum_{k=1}^{\infty} \big|B_{\rho_k}(y^k)\big|\\
&  \quad\le  c \epsilon \bigg[ \int_{E(\lambda/4,\tau_2 r)}|\nabla u|^{p(x)} \,dx  + \frac{1}{\delta_1^{1+\sigma_0} \lambda^{\sigma_0}} \int_{ B_{\tau_2 r} \cap \{ |F|^{p(x)}>\lambda\delta_1/4\}} |F|^{p(x)(1+\sigma_0)} \,dx\bigg]
\end{aligned}
\end{equation}
since the balls $B_{\rho_k}(y^k)$ are pairwise disjoint.

{\bf Step 3.}
To complete the proof, we use a truncation argument.
 For $j >0,$ we define
$|\nabla u|^{p(x)}_j := \min\left\{ |\nabla u|^{p(x)}, j\right\}$
and set
\[
E_j ( \lambda, \rho):= \left\{ y \in B_{\rho} : | \nabla u |^{p(x)}_j > \lambda\right\}\ \ \text{for } \lambda,\rho>0. 
\]
Note that $E_j ( \lambda,\rho) = E ( \lambda, \rho)$ if $\lambda< j$  whereas $E_j(\lambda,\rho)=\emptyset$ if $\lambda \ge j$.
Then for every $\lambda> \alpha \lambda_0$, the estimate \eqref{est:DuDvkLambda} yields
\[
\begin{aligned}
&\int_{E_j(K\lambda, \tau_1 r) }  |\nabla u|^{p(x)}\,dx \\
& \quad \le  c \epsilon \bigg[ \int_{E_j (\lambda/4,\tau_2 r)}|\nabla u|^{p(x)} \,dx  + \frac{1}{\delta_1^{1+\sigma_0} \lambda^{\sigma_0}} \int_{ B_{\tau_2 r} \cap \{ |F|^{p(x)}>\lambda\delta_1/4\}} |F|^{p(x)(1+\sigma_0)} \,dx\bigg]
\end{aligned}
\]
We multiply both sides of this inequality  by $\lambda^{q-2}$ and integrate with respect to $\lambda$ over $(\alpha\lambda_0, \infty)$. This gives
\[
\begin{split}
 J_0 &:=\int_{\alpha\lambda_0}^\infty \lambda^{q-2}\int_{ E_j(K\lambda, \tau_1 r)}   |\nabla u|^{p(x)}\,dxd\lambda\\
 & \leq c \epsilon \bigg( \int_{\alpha\lambda_0}^\infty \lambda^{q-2} \int_{E_j (\lambda/4,\tau_2 r)}|\nabla u|^{p(x)} \,dxd\lambda \\
 &\qquad\quad+\int_{\alpha\lambda_0}^\infty \lambda^{q-2-\sigma_0} \int_{ B_{\tau_2 r} \cap \{ |F|^{p(x)}>\lambda\delta_1/4\}}\frac{ |F|^{p(x)(1+\sigma_0)}}{\delta_1^{1+\sigma_0}} \,dxd\lambda\bigg) =: c\epsilon (J_1+J_2).
  \end{split}
\]
Applying Fubini's theorem, we then derive that
\[
\begin{split}
J_0 
&= \frac{1}{q-1}\, \int_{E_j (K\alpha\lambda_0, \tau_1 r)}
| \nabla u|^{p(x)} \bigg[\bigg(\frac{| \nabla u|^{p(x)}_j}{K}\bigg)^{q-1} - (\alpha\lambda_0)^{q-1} \bigg] \, dx,
 \end{split}
\]
and
\[
\begin{split}
J_1&= \int_{E_j(\alpha\lambda_0/4,\tau_2r)} | \nabla u|^{p(x)} \bigg(\int_{\alpha\lambda_0}^{ 4|\nabla u|^{p(x)}_j} \lambda^{q-2} \,d\lambda\bigg) dx \\
&\leq \frac{4^{q-1}}{q-1} \int_{B_{\tau_2 r}} | \nabla u|^{p(x)}\big( |\nabla u|^{p(x)}_j \big)^{q-1} \, dx,
 \end{split}
\]
Similarly, we have 
\[
\begin{split}
J_2
& \le  \int_{B_{\tau_2 r}}  \frac{ |F|^{p(x)(1+\sigma_0)}}{\delta_1^{1+\sigma_0}} \bigg( \int_{\alpha\lambda_0}^{ 4|F|^{p(x)}/\delta_1} \lambda^{q-2-\sigma_0} d \lambda \bigg)d x\\
& \le \frac{4^{q-1-\sigma_0}}{q-1-\sigma_0} \int_{B_{\tau_2 r}}  \bigg(\frac{|F|^{p(x)}}{\delta_1}\bigg)^{q}  dx,
 \end{split}
\]
from the fact that $\sigma_0  < q-1$.

Combining the estimates for $J_0$, $J_1$ and $J_2$ obtained above, we find that
\[\begin{split}
& \int_{E_j (K\alpha\lambda_0, \tau_1 r)}
| \nabla u|^{p(x)} \big( | \nabla u|^{p(x)}_j \big)^{q-1} \, dx\\
&\quad  \le (K\alpha\lambda_0)^{q-1} \int_{E_j (K\alpha\lambda_0, \tau_1 r)}
| \nabla u|^{p(x)}   \, dx\\
&\qquad + c\epsilon   \int_{B_{\tau_2 r}} | \nabla u|^{p(x)}\big( | \nabla u|^{p(x)}_j \big)^{q-1} \, dx +\frac{c\epsilon}{
\delta_1^q} \int_{B_{\tau_2 r}} |F|^{p(x)q}\,  dx.
\end{split}
\]
On the complementary set, the definition of $E_j$ yields
\[
 \int_{B_{\tau_1 r} \backslash E_j (K\alpha\lambda_0, \tau_1 r)}
| \nabla u|^{p(x)} \big( | \nabla u|^{p(x)}_j \big)^{q-1} \, dx \le (K\alpha\lambda_0)^{q-1}
 \int_{B_{\tau_1 r} }
| \nabla u|^{p(x)} \, dx .
\]
Adding the preceding two inequalities, we obtain
\[\begin{split}
& \int_{B_{\tau_1 r}}
| \nabla u|^{p(x)} \big( | \nabla u|^{p(x)}_j \big)^{q-1} \, dx\\
& \quad \le  2(K\alpha\lambda_0)^{q-1} \int_{B_{\tau_1 r} }
| \nabla u|^{p(x)}   \, dx\\
&\qquad + c_2 \epsilon   \int_{B_{\tau_2 r}} | \nabla u|^{p(x)}\big( | \nabla u|^{p(x)}_j \big)^{q-1} \, dx +\frac{c_2 \epsilon}{
\delta_1^q} \int_{B_{\tau_2 r}} |F|^{p(x)q}\,  dx,
\end{split}
\]
for some $c_2=c_2(n,\nu, L, \gamma_1, \gamma_2, q) >0$. At this stage, we choose $\epsilon \in(0,1)$ sufficiently small so that $c_2 \epsilon = \frac12$. This choice, in turn, determines the constants $\delta_1, \delta, r_0$ which depend only on $n,\nu, L, \gamma_1, \gamma_2,$ and $q$. Recalling the definition of $\alpha$ in \eqref{alpha}, we arrive at 
\begin{equation}\label{est:phiphik}
\begin{split}
\int_{B_{\tau_1 r}}
| \nabla u|^{p(x)} \big( | \nabla u|^{p(x)}_j \big)^{q-1} \, dx
& \le \frac12 \int_{B_{\tau_2 r}}
| \nabla u|^{p(x)} \big( | \nabla u|^{p(x)}_j \big)^{q-1} \, dx\\
& \hspace{-0.2cm} +\frac{c\lambda_0^{q-1}}{(\tau_2-\tau_1)^{n(q-1)}}\int_{B_{2r}} | \nabla u|^{p(x)}\,dx+ c \int_{B_{2 r}} |F|^{p(x)q}\,  dx.
\end{split}
\end{equation}
Then, applying a standard iteration argument for $1\le \tau_1 < \tau_2 \le 2$ (see, for instance, \cite[Chapter 4, Lemma 1.2]{HanLin11}), we infer that 
\[
\int_{B_{r}}| \nabla u|^{p(x)} \big( | \nabla u|^{p(x)}_j \big)^{q-1} \, dx 
\le c\lambda_0^{q-1}\int_{B_{2r}}  | \nabla u|^{p(x)}\,dx+ c \int_{B_{2 r}} |F|^{p(x)q}\,  dx.
\]

Finally, letting $j\to\infty$ and using Lebesgue's monotone convergence theorem, together with H\"older’s and Young's inequalities and the definition of $\lambda_0$ in \eqref{def:lambda0}, we conclude that
\[
\begin{split}
 &\fint_{B_{r}}| \nabla u|^{p(x)q} \,dx = \lim_{j\to\infty} \fint_{B_{r}}| \nabla u|^{p(x)} \big( | \nabla u|^{p(x)}_j \big)^{q-1} \, dx \\
&  \le c\lambda_0^{q-1}\fint_{B_{2r}}  | \nabla u|^{p(x)}\,dx+ c \fint_{B_{2 r}} |F|^{p(x)q}\,  dx\\
& \le c \bigg(\fint_{B_{2r}} |\nabla u|^{p(x)}\,dx\bigg)^{q} +  c\bigg(\fint_{B_{2r}} |F|^{p(x)(1+\sigma_0)}\,dx +1\bigg)^{\frac{q-1}{1+\sigma_0}} \fint_{B_{2r}}  | \nabla u|^{p(x)}\,dx \\
& \quad+ c \fint_{B_{2 r}} |F|^{p(x)q}\,  dx\\
& \le c \bigg(\fint_{B_{2r}} |\nabla u|^{p(x)}\,dx\bigg)^{q} +c\bigg(\fint_{B_{2r}} |F|^{p(x)(1+\sigma_0)}\,dx +1\bigg)^{\frac{q}{1+\sigma_0}} + c \fint_{B_{2 r}} |F|^{p(x)q}\,  dx\\
& \le c \bigg(\fint_{B_{2r}} |\nabla u|^{p(x)}\,dx\bigg)^{q} +c\bigg(\fint_{B_{2r}} |F|^{p(x)q}\,dx +1\bigg),
\end{split}\]
where, in the last inequality, we used Jensen's inequality with the fact that $\sigma_0 < q-1$.
This implies the desired estimate \eqref{CZestimate} and completes the proof. 
\end{proof}



%
\bibliographystyle{amsplain}

\end{document}